\documentclass{amsart}
\usepackage{latexsym}
\usepackage{amsmath}
\usepackage{amsthm}
\usepackage{amssymb}
\usepackage{hyperref}
\usepackage{color}
\usepackage{enumitem}
\usepackage{verbatim}
\usepackage{mathtools}

\usepackage{commath}
\newcommand{\vip}{\vskip0.15cm}

\newcommand{\E}{{\mathbb{E}}}

\newcommand{\R}{{\mathbb{R}}}

\newcommand{\be}{{\bf e}}

\newcommand{\bV}{{\bf V}}

\newcommand{\bxi}{{\bf \xi}}
\newcommand{\bXi}{{\bf \Xi}}

\newcommand{\cW}{{{\mathcal W}}}
\newcommand{\cL}{{{\mathcal L}}}

\newcommand{\cP}{{{\mathcal P}}}

\newcommand{\cE}{{{\mathcal E}}}

\newcommand{\Sp}{{\mathbb{S}}}

\newcommand{\beqn}{\begin{equation}}
\newcommand{\eeqn}{\end{equation}}
\newcommand{\bear}{\begin{eqnarray}}
\newcommand{\eear}{\end{eqnarray}}
\newcommand{\bean}{\begin{eqnarray*}}
\newcommand{\eean}{\end{eqnarray*}}

\def\beq{\begin{equation}}\def\eeq{\end{equation}}
\def\benu{\begin{enumerate}} \def\eenu{\end{enumerate}}

\def\Id{\operatorname{Id}}

\newtheorem{theo}{\indent Theorem}[section]

\newtheorem{rem}[theo]{\indent Remark}
\newtheorem{lem}[theo]{\indent Lemma}

\newtheorem{cor}[theo]{\indent Corollary}

\newcommand{\ud}{\,\mathrm{d}}
\begin{document}
\author[C Liu]{Chenguang Liu}
\address{Technische Universiteit Delft, Mekelweg 5, 2628 CD Delft, Netherlands}
\email{liucg92@gmail.com}
\title[Pointwise Propagation of Chaos]
{Fourier Method for Pointwise Propagation of Chaos in Stochastic Systems}

\subjclass[2020]{60K35,82C40, 35Q20, 35Q70}
\keywords{Pointwise propagation of chaos, Fourier duality, Gaussian bounds, Kac's particle systems}
\date{\today}

\begin{abstract}
We develop a Fourier method for pointwise propagation of chaos in systems of interacting particles.  Starting from smooth product data with Gaussian tails, we obtain (point-wise) convergence rates
arbitrarily close to $N^{-1}$ for each fixed marginal on bounded time
intervals, together with Gaussian decay in the velocity variables. Applications
include Kac systems for the Boltzmann and Landau equations with Maxwell
molecules,  linear velocity alignment. For
 interacting diffusions on the torus with smooth interactions, by a separate Fourier argument, we obtain a pointwise error bound of order
$N^{-1}$ for each fixed marginal, uniformly for $t\ge0$.
\end{abstract}
\maketitle
\enlargethispage{6pt}

\tableofcontents
\section{Introduction}

\subsection{Particle systems with controlled energy}

We fix a dimension $d\ge1$. For each $N\ge2$, let
$\bV_t=(V_t^1,\ldots,V_t^N)\in(\R^d)^N$ be an exchangeable c\`adl\`ag Feller
process. We write $F_N(t)$ for its law and $F_{N,k}(t)$ for the joint
law of its first $k$ coordinates, $1\le k\le N$. By exchangeability,
any $k$ distinct coordinates have the same joint law.

Let $\cL$ be a two-particle generator acting on test functions in
$C_b^2(\R^{2d})$. We assume that it commutes with interchange of the
two velocities. Write $\cL^{ij}=\cL_{v_i,v_j}$ for its action on
coordinates $i$ and $j$, with the other coordinates held fixed. The
$N$-particle backward generator and the corresponding forward equation
are
\begin{equation}\label{eq:master}
    \cL_N=\frac1N\sum_{1\le i<j\le N}\cL^{ij},
    \qquad
    \partial_t F_N=\cL_N^*F_N,
    \qquad
    F_N(0)=f_0^{\otimes N}.
\end{equation}
Here the star denotes the adjoint acting on measures or densities. We
work with the law of the specified Markov process and denote its
transition semigroup by $P_t^N$. Its dynamics are defined from every
deterministic initial configuration.

\paragraph{\bf (A) Momentum conservation and energy control.}
From every initial configuration, the process conserves total momentum
and partially preserves kinetic energy almost surely: for all $t\ge0$,
\begin{equation}\label{eq:particle-conservation}
    \sum_{i=1}^N V_t^i=\sum_{i=1}^N V_0^i,
    \qquad
   \lambda_t\Big[\sum_{i=1}^N |V_0^i|^2\Big] \le \sum_{i=1}^N |V_t^i|^2\le \sum_{i=1}^N |V_0^i|^2,
\end{equation}
for some $0<\lambda_t\le 1.$
We normalize the initial one-particle density by
\begin{align}\label{eq: norml}
    \int_{\R^d} v f_0(v)\,\ud v=0,
    \qquad
    \int_{\R^d}|v|^2 f_0(v)\,\ud v=d .
\end{align}

\paragraph{\bf (B) Fourier and Laplace duality.}
For $\tau\in\{-\mathrm{i},1\}$, put
\[
    \varphi_\tau(v,w;\xi,\eta)
      =\exp\!\bigl(\tau(v\cdot\xi+w\cdot\eta)\bigr).
\]
We assume $C_c^\infty(\R^{dN})\subset D(\cL_N)$  and the generator has the same action on the velocity and
frequency variables of $\varphi_\tau$:
\begin{equation}\label{eq:self_duality_generator}
    \cL_{v,w}\varphi_\tau(v,w;\xi,\eta)
    =\cL_{\xi,\eta}\varphi_\tau(v,w;\xi,\eta),
    \qquad v,w,\xi,\eta\in\R^d .
\end{equation}
The choices $\tau=-\mathrm{i}$ and $\tau=1$ correspond to the Fourier
and Laplace transforms, respectively.

\paragraph{\bf (C) Kinetic limit.}
Let $f_t$ be a probability density that solves the kinetic equation
\begin{equation}\label{eq:limit}
    \partial_t f_t(v)
    =\int_{\R^d}
       \bigl[\cL_{v,w}^*(f_t^{\otimes2})\bigr](v,w)\,\ud w,
    \qquad f_{t=0}=f_0,
\end{equation}
in the classical sense, where $f_t^{\otimes2}(v,w)=f_t(v)f_t(w)$. We
assume that, for each
fixed $t\ge0$, $F_{N,1}(t)$ converges weakly to $f_t(v)\,\ud v$ as
$N\to\infty$. We assume no rate for this convergence.
\begin{rem}
    For a result establishing marginal convergence in the Landau setting,
see Feng and Wang~\cite[Theorem~1.1]{feng2026kac}.

Two consequences will be used below. By exchangeability and~(A),
$\E [V_t^1]=0$ and $\E[|V_t^1|^2]\le d$ for every $N$ and $t$. The latter
bound gives uniform integrability of $|V_t^1|$, so the zero mean
passes to $f_t$. 
\end{rem}
\paragraph{\bf (D) Fourier cancellation.}
Assume that $M_6:=\sup_{t\ge0}\int_{\R^d}|v|^6 f_t(v)\,\ud v$ is
finite. With the convention
$\widehat f_t(x)=\int_{\R^d}e^{-\mathrm{i}x\cdot v}f_t(v)\,\ud v$,
let
\[
    T_t(x,y)
      =\bigl[\cL_{x,y}(\widehat f_t^{\otimes2})\bigr](x,y),
    \qquad
    \widehat f_t^{\otimes2}(x,y)=\widehat f_t(x)\widehat f_t(y).
\]
To isolate the interaction between the two frequencies, subtract the
contributions obtained when either frequency is zero:
\[
    R_t(x,y)=T_t(x,y)
       -T_t(x,0)\widehat f_t(y)-T_t(0,y)\widehat f_t(x).
\]
We assume that $R$ has the decomposition
\begin{equation}\label{eq:defect-split}
    R_t(x,y)=x^{\mathsf T}K_t y
       +u_t(x)\cdot y+u_t(y)\cdot x+\rho_t(x,y).
\end{equation}
Here $K_t\in\mathbb C^{d\times d}$ satisfies $K_t^{\mathsf T}=K_t$,
$u_t:\R^d\to\mathbb C^d$, and $\rho_t:\R^{2d}\to\mathbb C$.
The dot products are bilinear; no complex conjugation is taken.
For fixed $d$ and $\cL$, assume that a constant $C=C(M_6)$ bounds
these quantities uniformly for $t\ge0$ and $x,y\in\R^d$ as follows:
\begin{equation}\label{eq:defect-bounds}
    \begin{aligned}
        \|K_t\|&\le C, & |u_t(x)|&\le C|x|^2,\\
        |T_t(x,0)|&\le C|x|^2, &
        |\rho_t(x,y)|&\le C(1+|x|^2+|y|^2)|x|^2|y|^2 .
    \end{aligned}
\end{equation}

\subsection{Main result}

Write $W^{\infty,1}(\R^d)=\bigcap_{m\ge0}W^{m,1}(\R^d)$.

\begin{theo}[Gaussian bound for the k-particle error]\label{th: gau tail}
Assume \textup{(A)--(D)}. Let $N\ge 3$ and $F_N(t)$ be the law in
\eqref{eq:master}, with initial density $f_0^{\otimes N}$, and let
$f_t$ be the kinetic solution in \eqref{eq:limit}. Suppose that
$f_0\in W^{\infty,1}(\R^d)$ is a probability density and that, for
some $L_0>0$,
\begin{equation}\label{int: gau bound}
    f_0(v)\le L_0\exp\!\left(-\frac{|v|^2}{L_0}\right).
\end{equation}
For each $0<\varepsilon\le\tfrac13$, $2\le k\le N-1,$ there is a constant
$\widetilde C_{\varepsilon,k}>0$, independent of $N$ and $t\ge0$,
such that, for almost every $v_1,\cdots,v_k\in\R^{d}$,
\[
    \bigl|F_{N,k}(t,v_1\cdots,v_k)-f^{\otimes k}_t(v_1\cdots,v_k)\bigr|
    \le \widetilde C_{\varepsilon,k} \lambda_t^{-(kd+3)}
       \left(\frac tN\right)^{1-\varepsilon}
       \exp\!\left(-\frac{\sum_{i=1}^k|v_i|^2}{\widetilde C_{\varepsilon,k}}\right).
\]
The constant may depend on $\varepsilon$, $d$, $f_0,k$, and the cancellation
bound \eqref{eq:defect-bounds} for the fixed generator.
\end{theo}
For the Maxwell-molecule Kac systems in Section~\ref{sec: Kac},
Theorem~\ref{th: gau tail} gives a Gaussian-weighted pointwise
estimate for each fixed marginal, with an error factor
$(t/N)^{1-\varepsilon}$.
\vip
Combining this estimate with the  transport
inequalities of Fournier and Guillin~\cite{fournier2014particle}
yields the following corollary.
 
\begin{cor}\label{cor: w2 con}
Under the same Assumption of Theorem \ref{th: gau tail}, for each $0<\varepsilon\le\tfrac13$, there exist a constant $C_\varepsilon>0,$ such that 
\begin{align*}
    \E[\cW_2^2(\mu^N_{\bV_t},f_t) ]\le C_\varepsilon\Big[\lambda_t^{-(2d+3)/2}\left(\frac tN\right)^{(1-\varepsilon)/2}+r_d(N)\Big]
\end{align*}

where the empirical measure $\mu^N_{\bV_t}=N^{-1}\sum_{i=1}^N\delta_{V_t^i}$, $\cW_2$ is the Wasserstein-2 distance on $\cP_2(\mathbb R^d)\times \cP_2(\mathbb R^d)$ and we use the rate of Fournier and Guillin \cite[Theorem~1]{fournier2014particle} for $p=2$:
\begin{align*}
    r_d(N):=
  \begin{cases}
    N^{-1/2} & \text{if } d\in\{1,2,3\},\\[2pt]
    N^{-1/2}\log(1+N) & \text{if } d=4,\\[2pt]
    N^{-2/d} & \text{if } d\ge5 .
  \end{cases}
\end{align*}
\end{cor}
However, deriving entropic convergence estimates of the type obtained
in~\cite{carrapatoso2016propagation,carrillo2025relative,
feng2026uniform} from Theorem~\ref{th: gau tail} is not
straightforward. Relative entropy arguments often rely on
additional estimates, such as bounds on $\nabla^m\log f_t$
or $\nabla^m\log F_N(t)$, which are not provided by the theorem
and can be very difficult to establish.

 \subsection{Related work}

The study of propagation of chaos for stochastic particle systems
originates in Kac's program for deriving kinetic equations from
many-particle dynamics~\cite{kac1956foundations}.
Sznitman~\cite{sznitman1991topics} developed a general probabilistic
framework for this limit. Quantitative results describe how the
approximation error depends on the number of particles and on time.
For collision models, Mischler and
Mouhot~\cite{mischler2013kac} established an abstract consistency
and stability framework and obtained quantitative, uniform-in-time
propagation of chaos for important classes of Boltzmann particle
systems.

Fourier methods are particularly effective for Maxwell molecules,
whose collision operators admit a useful representation in frequency
variables. Gabetta, Toscani, and
Wennberg~\cite{gabetta1995metrics} introduced Fourier-based probability
metrics for the Boltzmann equation, and Toscani and
Villani~\cite{toscani1999probability} used such metrics to establish
uniqueness for Maxwell gases. More recently, Bonetto, Loss, and
Powell~\cite{bonetto2026reservoirs} used Duhamel's formula and a
Fourier-based distance to estimate the error in replacing finite
heat reservoirs by ideal thermostats.
Inspired by this approach, we compare the full particle
characteristic function with the Fourier transform of the
tensorized kinetic solution. Cancellation in the Fourier
consistency error, together with momentum conservation, controls
this difference. 

Our principal applications concern Kac particle systems associated
with the Boltzmann and Landau equations for Maxwell molecules.
Propagation of chaos for these systems has been studied by several
methods. Recent work has also extended particle approximations to
singular interactions. For the Landau equation, Feng and
Wang~\cite{feng2026kac} treated the full range of interaction
potentials, including Coulomb interactions, while
Tabary~\cite{tabary2025propagation} established propagation of chaos
for very soft and Coulomb potentials through a tightness and
uniqueness argument. For the Boltzmann equation, Fournier and
Mischler~\cite{fournier2025moderately} treated moderately soft
potentials, and Tabary~\cite{tabary2026propagation} addressed
very soft potentials.

For the Landau equation with Maxwell molecules,
Carrapatoso~\cite{carrapatoso2016propagation} established
quantitative propagation of chaos and entropic chaos uniformly
in time. Feng, Liu, and Wang~\cite{feng2026uniform} subsequently
obtained explicit uniform-in-time bounds on the normalized
relative entropy. Fournier and Guillin~\cite{fournier2017kac}
developed a coupling approach for conservative Landau systems
with hard potentials and Maxwell molecules. More recently,
Feng and Wang~\cite{feng2026quantitative} established the first
quantitative propagation of chaos result for Kac's particle
approximation of the Landau equation with Coulomb interactions,
combining finite-time relative entropy estimates with relaxation
to equilibrium to obtain uniform-in-time bounds. For Boltzmann
systems with Maxwell molecules, Cortez and
Fontbona~\cite{cortezfontbona2018} obtained quantitative
Wasserstein estimates, including uniform-in-time bounds.
Transport estimates for hard and soft potentials appear
in~\cite{heydecker2022kac,liu2024hard,liu2026moderately}.
Our Boltzmann and Landau applications provide pointwise
estimates on fixed-particle marginal densities with a Gaussian
weight. Under stronger initial regularity and Gaussian decay
assumptions, Corollary~\ref{cor: w2 con} also gives a rate
arbitrarily close to $N^{-1/2}$ for the expected squared
Wasserstein-2 error of the empirical measure on bounded time
intervals. We discuss the comparison with existing estimates
in Remark~\ref{rem: com}.

Our applications also include alignment models.
Ha and Liu~\cite{ha2009simple} used stability
and flocking estimates to study the mean-field limit. Cheng, Ha, Lee, and Wang~\cite{cheng2026kinetic}
derived an explicit solution of the
spatially homogeneous equation associated with a large-scale limit
of an alignment model.
We consider spatially homogeneous alignment with constant
communication strength. A deterministic lower bound on the
retained kinetic energy places this dissipative system within
the same abstract framework as the conservative collision
models.

In the final part, we study interacting diffusions on the torus.
Relative entropy methods yield quantitative propagation of chaos
for singular interaction
kernels~\cite{jabin2018quantitative,guillin2024uniform}.
Quantitative estimates for fixed-particle marginals have also
been obtained through relative-entropy analysis of the BBGKY
hierarchy~\cite{lacker2023hierarchies,lackerleflem2023sharp}
and $L^2$-based expansions~\cite{hesschildsrowan2025higher}.
Related work establishes weak error estimates for smooth
functionals of the empirical
measure~\cite{delaruetse2025uniform}.
Our argument builds on Xie's uniform-in-time Fourier
estimates~\cite{xie2025chaos}. Under the same strong-diffusion
condition, with smooth interaction kernels and initial densities,
we combine these estimates with the Fourier BBGKY hierarchy
and heat-semigroup smoothing to obtain uniform-in-time
pointwise bounds on the marginal errors.

\section{Proof of the Gaussian error estimate}
\subsection{Uniform Fourier and Laplace bounds}

The prefactor in the following Fourier estimate is exactly one. This allows us
to take tensor products without introducing a constant that grows with $N$.

\begin{lem}\label{lem: bound hat f}
Let $f_0\in\mathcal P_2(\R^d)\cap W^{\infty,1}(\R^d)$ be a centered probability
density. For every $p\ge4$ there exists $c_p=c_p(f_0)>0$ such that
\[
    |\widehat f_0(\xi)|\le(1+c_p|\xi|^2)^{-p},
    \qquad \xi\in\R^d.
\]
\end{lem}

\begin{proof}
It suffices to prove the estimate for integer $p\ge4$, since the bound for a larger integer implies the bound for any smaller real exponent. We consider small frequencies, a compact annulus, and large frequencies.

The covariance matrix $\int v\otimes v\,f_0(v)\,\ud v$ is positive definite. Indeed, if $\int(v\cdot u)^2f_0(v)\,\ud v=0$ for some $u\ne0$, then $f_0$ would be supported on the hyperplane $\{v:v\cdot u=0\}$, contradicting its absolute continuity. Since $f_0$ is centered and has finite second moment,
\begin{align*}
    |\widehat f_0(x)|^2
     =& \int_{\R^{d}}  \int_{\R^{d}} e^{-i (v_1-v_2)\cdot x } f_0 (v_1)f_0 (v_2) \ud v_1 \ud v_2= Re \Big(\int_{\R^{d}}  \int_{\R^{d}} e^{-i (v_1-v_2)\cdot x } f_0 (v_1)f_0 (v_2) \ud v_1 \ud v_2\Big)\\
     =& \int_{\R^{d}}  \int_{\R^{d}}  \cos((v_1-v_2)\cdot x)  f_0 (v_1)f_0 (v_2) \ud v_1 \ud v_2\\
     =& 1-\frac{1}{2}\int_{\R^{d}}  \int_{\R^{d}}  ((v_1-v_2)\cdot x)^2  f_0 (v_1)f_0 (v_2) \ud v_1 \ud v_2+ o(|x|^2)\\
     =& 1-\int_{\R^{d}}    (v\cdot x)^2  f_0 (v) \ud v + o(|x|^2) \le 1-a|x|^2+ o(|x|^2).
\end{align*}

Consequently, there exist $a,\rho>0$ such that $|\widehat f_0(x)|\le1-a|x|^2$ for $|x|\le\rho$. If $c_p\le a/p$, convexity of $u\mapsto(1+u)^{-p}$ gives
\[
    |\widehat f_0(x)|\le1-a|x|^2\le1-pc_p|x|^2\le(1+c_p|x|^2)^{-p},\qquad |x|\le\rho.
\]

We also have $|\widehat f_0(x)|<1$ for every $x\ne0$. To see this, let $V$ have density $f_0$. Equality at a nonzero $x$ would imply
\[
    \mathbb E\bigl[|e^{-ix\cdot V}-\mathbb E[e^{-ix\cdot V}]|^2\bigr]
    =1-|\widehat f_0(x)|^2=0.
\]
Thus $e^{-ix\cdot V}$ would be constant almost surely, and $V$ would be supported on a countable union of parallel hyperplanes, again contradicting absolute continuity.

Finally, Fourier differentiation yields $|x|^{2p}|\widehat f_0(x)|\le\|(-\Delta)^pf_0\|_{L^1}$. Let $A=\max\{1,\|(-\Delta)^pf_0\|_{L^1}\}$, choose $R\ge\max\{\rho,\sqrt2 A^{1/(2p)}\}$, and let $q=\max\{1/2,\max_{\rho\le|x|\le R}|\widehat f_0(x)|\}<1$. Taking
\[
    c_p=\min\left\{\frac ap,\frac{q^{-1/p}-1}{R^2},\frac1{2A^{1/p}}\right\}>0,
\]
we obtain $|\widehat f_0(x)|\le q\le(1+c_p|x|^2)^{-p}$ on the annulus $\rho\le|x|\le R$. For $|x|\ge R$,
\[
    (1+c_p|x|^2)^p|\widehat f_0(x)|
    \le A\bigl(|x|^{-2}+c_p\bigr)^p\le1.
\]
The three regions cover $\mathbb R^3$ and prove the claim.
\end{proof}

\begin{lem}
Under the assumptions of Theorem~\ref{th: gau tail}, let $P_t^N$ be the
backward Markov semigroup of $\cL_N$ acting on the frequency variable
$\Xi=(\xi_1,\ldots,\xi_N)\in(\R^d)^N$. Then
\begin{equation}\label{eq: dyna fou FN}
    \partial_t\widehat F_N(t,\Xi)
    =\cL_N^{(\Xi)}\widehat F_N(t,\Xi),
\end{equation}
and
\begin{equation}\label{eq: sem FN}
    \widehat F_N(t,\Xi)
    =P_t^N\bigl[\widehat F_N(0,\cdot)\bigr](\Xi).
\end{equation}
\end{lem}

\begin{proof}
Let $\varphi(V,\Xi)=e^{-i\Xi\cdot V}$ and using the weak formulation  and
\eqref{eq:self_duality_generator}, we obtain 
\begin{align*}
    \partial_t\widehat F_N(t,\Xi)
    &=\int_{\R^{dN}}
      \cL_N^{(V)}\varphi(V,\Xi)\,F_N(t,\ud V)\\
    &=\int_{\R^{dN}}
      \cL_N^{(\Xi)}\varphi(V,\Xi)\,F_N(t,\ud V)\\
    &=\cL_N^{(\Xi)}\widehat F_N(t,\Xi),
\end{align*}
which proves \eqref{eq: dyna fou FN}

For the equality \eqref{eq: sem FN}, we consider $\boldsymbol\Xi_u$ be another Markov process  by the semigroup $P_t^N$
 with deterministic initial
state $\boldsymbol\Xi_0=\Xi$, independent of the entire
particle process $\mathbf V$. By {\bf (B)}, we have $\ud \E[\varphi(\bV_s^N,\bXi_{t-s}^N)]/\ud s=0$.   Hence
\begin{equation}\label{eq:semigroup_duality}
\hat F_N(t,\Xi)=\E[\varphi(\bV_t,\Xi)]
=\E[\varphi(V_0,\bXi_t)]=P_t^N(\hat F_N (0))(\Xi).
\end{equation}

\end{proof}

\begin{cor}[Propagation of exponential moments]\label{prop:Bol_exponential_moments}
Assume {\bf (A)} and the exponential duality and the domain conditions in
(B). Let $F_N(0)=f_0^{\otimes N}$, where $f_0$ is centered
and $\int_{\R^d}e^{\sigma_0|v|^2}f_0(v)\,\ud v<\infty$ for some $\sigma_0>0$.
There exists $a_0=a_0(f_0)>0$ such that
\[
    \sup_{N\ge2,\,t\ge0}\int_{\R^d}e^{a_0|v|^2}F_{N,1}(t,\ud v)\le8 .
\]
\end{cor}

\begin{proof}
For the Laplace kernel
\begin{equation}\label{eq:duality_H}
    \mathcal H(V,\Xi)
    =\exp\left(\sum_{k=1}^N v_k\cdot\xi_k\right),
\end{equation}
integrate the deterministic-state identity \eqref{eq:semigroup_duality}
against $f_0^{\otimes N}$. By Tonelli and independence, writing
$M_0(q)=\int e^{q\cdot v}f_0(v)\,\ud v$, we get
\begin{equation}\label{eq:dual_laplace}
    \E\Big[\exp\left(\sum_{k=1}^N \xi_k\cdot V_t^k\right)\Big]
    =\E_{\Xi}\Big[\prod_{k=1}^N M_0(\Xi_t^k)\Big].
\end{equation}
Here $\Xi_t=(\Xi_t^1,\ldots,\Xi_t^N)$ obeys the same conservation
laws as the velocity process $\bV_t$.

For $|q|\ge1$, Young's inequality gives, for a sufficiently large $C_0$,
\begin{equation}\label{eq:M0_gaussian}
    M_0(q)\le e^{|q|^2/(4\sigma_0)}
    \int_{\R^d}e^{\sigma_0|v|^2}f_0(v)\,\ud v
    \le e^{C_0|q|^2}.
\end{equation}
For $|q|\le1$, the linear term integrates to zero. Taylor's formula gives,
after increasing $C_0$ if necessary,
\begin{equation}\label{eq:M0_gaussian1}
    M_0(q)\le1+\frac{|q|^2}{2}\int_{\R^d}|v|^2e^{|v|}f_0(v)\,\ud v
    \le e^{C_0|q|^2},
\end{equation}
where finiteness follows from the initial exponential moment.
By \eqref{eq:M0_gaussian} and \eqref{eq:M0_gaussian1}, the product in \eqref{eq:dual_laplace} is
bounded by $\exp(C_0\sum_k|\xi_k|^2)$. In particular, at
$\Xi=(q,0,\ldots,0)$,
\begin{equation}\label{eq:one_particle_subgaussian}
    \E [e^{q\cdot V_t^1}]\le e^{C_0|q|^2},\qquad q\in\R^d.
\end{equation}
For a standard Gaussian $G$ in $\R^d$, independent of the particles,
\begin{equation}\label{eq:gaussian_identity}
    e^{a|y|^2}=\E [e^{\sqrt{2a}\,G\cdot y}],\qquad a>0 .
\end{equation}
By Tonelli and \eqref{eq:one_particle_subgaussian},
\begin{equation}\label{eq:centered_exp_moment}
    \E [e^{a|V_t^1|^2}]\le \E [e^{2aC_0|G|^2}]
    =(1-4aC_0)^{-d/2},\qquad 0<a<(4C_0)^{-1}.
\end{equation}
Taking $a_0=(1-8^{-2/d})/(4C_0)$ yields
\begin{equation}\label{eq:uniform_cutoff_final}
    \sup_{N\ge2,\,t\ge0}\E [e^{a_0|V_t^1|^2}]\le8 .
\end{equation}
\end{proof}

\begin{cor}\label{cor: bound FN+fN}
Under the assumptions of Theorem~\ref{th: gau tail}, for every integer $k\ge1$
there is $L_k=L_k(f_0)\ge2$ such that
\[
    \sum_{j=0}^k\|\nabla^j f_t\|_{L^\infty}\le L_k \lambda_t^{-(d+k)/2}.
\]
\end{cor}

\begin{proof}
Fix $p\ge4$. By \eqref{eq: sem FN}, initial factorization, and
Lemma~\ref{lem: bound hat f},
\begin{equation}\label{eq:full-fourier-decay}
    \begin{aligned}
    |\widehat F_N(t,\Xi)|
    &\le \E_{\Xi}
        \prod_{j=1}^N(1+c_p|\Xi_t^j|^2)^{-p}\\
    &\le \E_{\Xi}
        \left(1+c_p\sum_{j=1}^N|\Xi_t^j|^2\right)^{-p}
     \le \left(1+c_p\lambda_t \sum_{j=1}^N|\xi_j|^2\right)^{-p}.
    \end{aligned}
\end{equation}
The second inequality uses $\prod_j(1+a_j)\ge 1+\sum_j a_j$ for $a_j\ge0$. Setting all but one frequency
to zero gives
\begin{equation}\label{ineq: bhatF}
    |\widehat F_{N,1}(t,\xi)|\le(1+c_p\lambda_t|\xi|^2)^{-p}.
\end{equation}
By (C), the characteristic functions converge at every fixed $t,\xi$, so
\begin{equation}\label{ineq: hatff1}
    |\widehat f_t(\xi)|\le(1+c_p \lambda_t|\xi|^2)^{-p},\qquad t\ge0 .
\end{equation}
Choose $2p>d+k$. Then $(1+|\xi|^k)(1+c_p\lambda_t|\xi|^2)^{-p}$ is integrable on
$\R^d$. Fourier inversion and differentiation under the integral give the
claimed bounds.
\end{proof}

\subsection{Gaussian decay of the pair densities}

\begin{lem}\label{lem: FN+fN}
Under the assumptions of Theorem~\ref{th: gau tail}, $F_{N,k}(t)$ and
$f_t^{\otimes k}$ have continuous density representatives satisfying
\[
    F_{N,k}(t,v_1,\cdots,v_k)+f^{\otimes k}_t(v_1,\cdots,v_k)
    \le C_k \lambda^{-kd/2}_t e^{-\sum_{i=1}^k|v_i|^2/C_k}
\]
for all $N\ge2$, $t\ge0$ and $v_1\cdots v_k\in\R^{d}$, with $C_k$ independent of $N,t$.
\end{lem}

\begin{proof}
We make all but the first $k$-frequencies in \eqref{eq:full-fourier-decay} to
zero. For every $p\ge4$,
\begin{equation}\label{ineq: bhatF2}
    |\widehat F_{N,k}(t,\xi_1,\cdots,\xi_k)|
    \le\bigl(1+c_p\lambda_t\sum_{i=1}^k|\xi_i|^2\bigr)^{-p}.
\end{equation}
Likewise, \eqref{ineq: hatff1} gives
\begin{equation}\label{ineq: hatff}
    \prod_{j=1}^k|\widehat f_t(\xi_j)|
    \le\prod_{j=1}^k(1+c_p\lambda_t|\xi_j|^2)^{-p}
    \le\bigl(1+c_p\lambda_t\sum_{i=1}^k|\xi_i|^2\bigr)^{-p}.
\end{equation}
Choose $p\ge4$ with $p>(kd+1)/2$. Then
$(1+|\zeta|)(1+c_p\lambda_t|\zeta|^2)^{-p}$ is integrable on $\R^{kd}$. Inverting each transform, rescaling the $kd$ frequencies by $\sqrt{\lambda_t}$ gives a nonnegative  density $u$ with  $\norm{u}_{\infty}\le C\lambda_t^{-kd/2}$
and $\norm{\nabla u}_{\infty}\le L_t:= C\lambda_t^{-(kd+1)/2}$.

Each one-particle marginal of $F_{N,k}(t)$ satisfies
\eqref{eq:uniform_cutoff_final} by exchangeability. By (C) and lower
semicontinuity, the same exponential moment bound holds for $f_t$. Let $u_k$ be either $F_{N,k}$ or $f^{\otimes k}$,H\"older’s inequality gives 
\begin{equation}\label{ineq: exp ff}
    \int_{\R^{kd}} e^{a_0\sum_{i=1}^k|v_i|^2/k}u_k\,\ud v_1\cdots \ud v_k
    \le\prod_{i=1}^k\left(\int e^{a_0|v_i|^2}u_k\right)^{1/k}
      \le 8.
\end{equation}

Fix $z=(v_1,\cdots,v_k)$ and $0<r\le1$. For $y\in B_k(z,r)$ one has
$|y|^2\ge |z|^2/2-r^2$. Averaging $u(z)\le u(y)+L_tr$ over this ball and
using \eqref{ineq: exp ff}, we obtain
\begin{equation}\label{ineq: mean uLr}
    u(z)\le\frac{1}{|B(z,r)|}\int_{B(z,r)}u(y)\,\ud y+L_tr
    \le C r^{-kd}e^{-a_0|z|^2/(2k)}+L_tr .
\end{equation}
Choose $ r=\sqrt{\lambda_t}
   \exp\!\left(-\frac{a_0|z|^2}{2k(kd+1)}\right).$
Since $0<\lambda_t\le1$, this radius belongs to $(0,1]$.
For this choice,
\[
 r^{-kd}e^{-a_0|z|^2/(2k)}
 =\lambda_t^{-kd/2}
   e^{-a_0|z|^2/[2k(kd+1)]},
\]
and, since $L_t=C_k\lambda_t^{-(kd+1)/2}$, $ L_t r
 =C_k\lambda_t^{-kd/2}
   e^{-a_0|z|^2/[2k(kd+1)]}.$

Consequently, \eqref{ineq: mean uLr} gives $u(z)\le C_k\lambda_t^{-kd/2}
   e^{-a_0|z|^2/[2k(kd+1)]}.$
Applying this estimate to both densities, adding, and enlarging
$C_k$ proves the lemma.
\end{proof}

\subsection{Cancellation in the Fourier generator}

\begin{lem}\label{lem: Fourier product sums}
Let $f$ be a probability density on $\R^d$ with mean zero and finite
second moment, let $u:\R^d\to\mathbb C^d$ satisfy $|u(x)|\le C|x|^2$,
and let $K\in\mathbb C^{d\times d}$. For
$\Xi=(\xi_1,\ldots,\xi_N)\in\R^{dN}$, write
$\cE(\Xi)=\sum_i|\xi_i|^2$ and $\cP(\Xi)=\sum_i\xi_i$. Then
\begin{align}
    \left|\sum_{i,j=1}^N u(\xi_i)\cdot\xi_j
                \prod_{k\notin\{i,j\}}\hat f(\xi_k)\right|
    &\le C\cE(\Xi)
       \bigl(|\cP(\Xi)|+\cE(\Xi)^{3/2}\bigr),
       \label{ineq: sumuxipi}\\
    \left|\sum_{i,j=1}^N\xi_i^{\top}K\xi_j
                \prod_{k\notin\{i,j\}}\hat f(\xi_k)\right|
    &\le C\|K\|\bigl(|\cP(\Xi)|^2+\cE(\Xi)^2+\cE(\Xi)^3\bigr).
       \label{ineq: sumxiKxij}
\end{align}
The constants depend only on the second moment of $f$ and the constant
in the bound on $u$, and are independent of $N$. Dot products are
bilinear, and $\|K\|$ is the Euclidean operator norm. 
\end{lem}

\begin{proof}
For brevity, we write $\phi_i=\hat f(\xi_i)$ and suppress the argument
$\Xi$ in $\cE,\cP$. Centering and the finite second moment give
$|\phi_i|\le1$ and $|1-\phi_i|\le C|\xi_i|^2$, by
$|e^{-is}-1+is|\le s^2/2$. For each fixed $i$, the exact identity
\[
    \sum_{j=1}^N\xi_j\prod_{k\notin\{i,j\}}\phi_k
    =\cP\prod_{k\ne i}\phi_k
     +\sum_{j\ne i}\xi_j(1-\phi_j)
                      \prod_{k\notin\{i,j\}}\phi_k
\]
keeps the diagonal term unchanged. Its absolute value is at most
$|\cP|+C\sum_j|\xi_j|^3\le|\cP|+C\cE^{3/2}$.
Multiplying by $u(\xi_i)$ and summing in $i$ proves
\eqref{ineq: sumuxipi}.

For the quadratic sum, expanding the missing characteristic factors
gives
\begin{align}
    &\sum_{i,j=1}^N\xi_i^{\top}K\xi_j
                         \prod_{k\notin\{i,j\}}\phi_k\nonumber\\
    &\quad=\left(\prod_{k=1}^N\phi_k\right)\cP^{\top}K\cP
      +\sum_{i=1}^N(1-\phi_i)\prod_{k\ne i}\phi_k
        \bigl(\xi_i^{\top}K\cP+\cP^{\top}K\xi_i-\xi_i^{\top}K\xi_i\bigr)\nonumber\\
    &\qquad\quad
      +\sum_{i\ne j}(1-\phi_i)(1-\phi_j)\xi_i^{\top}K\xi_j
                             \prod_{k\notin\{i,j\}}\phi_k\label{eq: hard}.
\end{align}
To see \eqref{eq: hard}, we notice that \(
1=\phi_i\phi_j+(1-\phi_i)\phi_j
  +\phi_i(1-\phi_j)+(1-\phi_i)(1-\phi_j)
\) for $i\ne j$ and multiplying by \(\xi_i^\top K\xi_j\prod_{k\notin\{i,j\}}\phi_k\). we get and summing with $i\ne j$ implies
\begin{align*}
    \sum_{i,j=1}^N\xi_i^{\top}K\xi_j
                         \prod_{k\notin\{i,j\}}\phi_k = \sum_{i\ne j}^N\xi_i^{\top}K\xi_j
                         \prod_{k\notin\{i,j\}}\phi_k+\sum_{i=1}^N \xi_i^{\top}K\xi_i
                         \prod_{k\ne i}\phi_k\\
=         \left(\prod_{k=1}^N\phi_k\right)\sum_{i\ne j}^N\xi_i^{\top}K\xi_j +\sum_{i=1}^N(1-\phi_i)\prod_{k\ne i}\phi_k
        \xi_i^{\top}K(\cP-\xi_i)\\
        +\sum_{j=1}^N(1-\phi_j)\prod_{k\ne j}\phi_k
        (\cP-\xi_j)^{\top}K\xi_j\\
+\sum_{i\ne j}(1-\phi_i)(1-\phi_j)\xi_i^{\top}K\xi_j
                             \prod_{k\notin\{i,j\}}\phi_k+\sum_{i=1}^N \xi_i^{\top}K\xi_i
                         \prod_{k\ne i}\phi_k,
\end{align*}
which is exactly $\eqref{eq: hard}.$
Taking
absolute values and using the bounds on $\phi_i$ yields
\begin{align*}
    \left|\sum_{i,j=1}^N\xi_i^{\top}K\xi_j
                         \prod_{k\notin\{i,j\}}\phi_k\right|
    &\le C\|K\|\left[
       |\cP|^2+|\cP|\sum_i|\xi_i|^3+\sum_i|\xi_i|^4
                 +\left(\sum_i|\xi_i|^3\right)^2\right]\\
    &\le C\|K\|\bigl(|\cP|^2+\cE^2+\cE^3\bigr).
\end{align*}
Here $\sum_i|\xi_i|^r\le\cE^{r/2}$ for $r\ge2$, and Young's
inequality absorbs $|\cP|\cE^{3/2}$ into $|\cP|^2+\cE^3$.
This proves \eqref{ineq: sumxiKxij}. Finally, removing the diagonal
terms costs at most
$C\sum_i|\xi_i|^3\le C\cE^{3/2}$ in the first sum and
$\|K\|\sum_i|\xi_i|^2=\|K\|\cE$ in the second. This finishes the proof.
\end{proof}

\begin{lem}\label{lem: LNhatf}
Under the assumptions of Theorem~\ref{th: gau tail}, there is a constant
$C$ independent of $N$ and $t$ such that
\[
 \bigl|\widehat F_N(t,\Xi)-\widehat f_t^{\otimes N}(\Xi)\bigr|
 \le\frac{Ct}{N}\bigl(1+|\cP(\Xi)|+\cE(\Xi)\bigr)^3,
 \qquad N\ge2,\quad t\ge0 .
\]
Here $\widehat f_t^{\otimes N}(\Xi)=\prod_{i=1}^N\widehat f_t(\xi_i)$.
\end{lem}

\begin{proof}
Write $g_t=\widehat f_t^{\otimes N}$ and let $T_t$ and $R_t$ be as in
assumption~(D). Fourier transformation of \eqref{eq:limit}
gives
\begin{equation}\label{eq: fourier Lau}
    \partial_t\widehat f_t(\xi)=T_t(\xi,0).
\end{equation}
In detail, put $e_{\xi,\eta}(v,w)=e^{-\mathrm{i}(\xi\cdot v+\eta\cdot w)}$.
By adjointness and \eqref{eq:self_duality_generator},
\[
\begin{aligned}
 \partial_t\widehat f_t(\xi)
   &=\left.\int_{\R^{2d}}e_{\xi,\eta}(v,w)\,
             (\cL_{v,w}^{*}f_t^{\otimes2})(v,w)\,\ud v\,\ud w
     \right|_{\eta=0}\\
   &=\left.\int_{\R^{2d}}(\cL_{\xi,\eta}e_{\xi,\eta})(v,w)\,
             f_t(v)f_t(w)\,\ud v\,\ud w\right|_{\eta=0}\\
   &=\left.\cL_{\xi,\eta}
        \bigl[\widehat f_t(\xi)\widehat f_t(\eta)\bigr]\right|_{\eta=0}.
\end{aligned}
\]
The frequency generator acts on the full two-variable function before
$\eta$ is set to zero. Symmetry under particle exchange also gives
$T_t(0,\xi)=T_t(\xi,0)$.

Each index belongs to $N-1$ unordered pairs, we have 
\begin{align*}
    \partial_t\widehat f^{\otimes N}=  \sum_iT(\xi_i,0)\prod_{k\ne i}\widehat f(\xi_k)= \frac{1}{2N} \sum_{i,j=1}^N\Big(T(\xi_i,0)\prod_{k\ne i}\widehat f(\xi_k)+T(\xi_j,0)\prod_{k\ne j}\widehat f(\xi_k)\Big)\\
=\frac1N\biggl[\sum_{i<j}\Big(T(\xi_i,0)\prod_{k\ne i}\widehat f(\xi_k)+T(\xi_j,0)\prod_{k\ne j}\widehat f(\xi_k)\Big)
+\sum_iT(\xi_i,0)\prod_{k\ne i}\widehat f(\xi_k)\biggr]
\end{align*}

so the tensor product rule gives the exact identity
\begin{equation}\label{eq: lnhatf}
\begin{aligned}
\cL_N\widehat f^{\otimes N}-\partial_t\widehat f^{\otimes N}
=\frac1N\biggl[&\sum_{i<j}R(\xi_i,\xi_j)\prod_{k\ne i,j}\widehat f(\xi_k)\\
&-\sum_iT(\xi_i,0)\prod_{k\ne i}\widehat f(\xi_k)\biggr].
\end{aligned}
\end{equation}

Apply Lemma  ~\ref{lem: Fourier product sums} and the Assumption {\bf (D)} to the $u$ and $K$ terms in \eqref{eq: lnhatf}. The remaining terms satisfy
$\sum_{i<j}|\rho(\xi_i,\xi_j)|\le C(\cE^2+\cE^3)$ and
$\sum_i|T(\xi_i,0)|\le C\cE$.
Since $|\widehat f|\le1$, these estimates give
\[
\bigl|\cL_N\widehat f_t^{\otimes N}-\partial_t\widehat f_t^{\otimes N}\bigr|
\le\frac CN\bigl(1+|\cP|+\cE\bigr)^3.
\]

Recall $P_t^N$ be the semigroup of $\cL_N$. The common initial condition and Duhamel's formula therefore give
\[
\widehat F_N(t)-\widehat f_t^{\otimes N}
=\int_0^tP_{t-s}^N\bigl[\cL_N\widehat f_s^{\otimes N}
-\partial_s\widehat f_s^{\otimes N}\bigr]\,\ud s.
\]
Finally, $P_t^N$ is a Markov semigroup. By (A), the frequency
process conserves $\cP$ and satisfies
$\cE(\Xi_r)\le\cE(\Xi)$ when started from $\Xi$. Consequently,
\[
P_r^N\!\left[(1+|\cP|+\cE)^3\right](\Xi)
\le (1+|\cP(\Xi)|+\cE(\Xi))^3.
\]
Applying this bound to the integrand in Duhamel's formula
proves the claim $| \hat F_N(t,\bxi)- \hat f_t^N(\bxi)|\le  \frac{Ct}{N} \Big(1+|\cP(\bxi)|+\cE(\bxi)\Big)^3$.

\end{proof}

\subsection{Proof of Theorem~\ref{th: gau tail}}

\begin{proof}
Evaluate Lemma~\ref{lem: LNhatf} at $\xi_{k+1}=\cdots=\xi_N=0$ and combine it with \eqref{ineq: bhatF2} and \eqref{ineq: hatff}. Since $|\sum_{i=1}^k\xi_i|\le C_k(1+\sum_{i=1}^k|\xi_i|^2)$, for every integer $p\ge kd+1$ we obtain
\begin{align*}
    &\bigl|\widehat F_{N,k}(t,\xi_1,\cdots,\xi_k)-\widehat f^{\otimes k}_t(\xi_1,\cdots,\xi_k)\bigr|\\
    &\qquad\le C_{p,k}\min\left\{\frac{t}{N}(1+\sum_{i=1}^k|\xi_i|^2)^3,
       (1+c_p\lambda_t\sum_{i=1}^k|\xi_i|^2)^{-p}\right\}.
\end{align*}
For $R\ge1$, Fourier inversion and integration over the ball $\sum_{i=1}^k|\xi_i|^2\le R^2$ and its complement give
\begin{align*}
    \|F_{N,k}(t)-f_t^{\otimes k}\|_{L^\infty}
    &\le\frac{C_{p,k}t}{N}\int_{\sum_{i=1}^k|\xi_i|^2\le R^2}
       (1+\sum_{i=1}^k|\xi_i|^2)^3\\
    &\quad+C_{p,k}\int_{\sum_{i=1}^k|\xi_i|^2>R^2}
       (1+\lambda_t \sum_{i=1}^k|\xi_i|^2)^{-p}\\
    &\le C_{p,k}\left(\frac{t}{N}R^{kd+6}+\lambda_t^{-p}R^{kd-2p}\right).
\end{align*}
When $0<t\le N$, choose $R=(N\lambda_t^{-p}/t)^{1/(2p+6)}$. The two terms then have the same order, and
\[
    \|F_{N,k}(t)-f_t^{\otimes k}\|_{L^\infty}
    \le  C_p \lambda_t^{-p(kd+6)/(2p+6)}(t/N)^{(2p-kd)/(2p+6)} .
\]
For $t\ge N$, the same bound follows from Lemma~\ref{lem: FN+fN}. At $t=0$, the difference vanishes because the initial law is tensorized.

It remains to retain the Gaussian decay. Fix $0<\varepsilon\le1/2$ and choose an integer $p\ge (kd+6)/\varepsilon-3$, so that $(2p-kd)/(2p+6)\ge1-\varepsilon/2$. Lemma~\ref{lem: FN+fN} also gives
\[
    |F_{N,k}-f^{\otimes k}_t|\le C_k \lambda_t^{-kd/2}e^{-(\sum_{i=1}^k|v_i|^2)/C_k}.
\]
For $0<t\le N$, interpolation with the preceding uniform estimate yields
\[
\begin{aligned}
 &|F_{N,k}(t,v_1,\ldots,v_k)-f_t^{\otimes k}(v_1,\ldots,v_k)|\\
 &\quad\le
 \left(
 C_{p,k}\lambda_t^{-p(kd+6)/(2p+6)}
 \left(\frac tN\right)^{(2p-kd)/(2p+6)}
 \right)^{1-\varepsilon/2}
 \left(
 C_k\lambda_t^{-kd/2}
 e^{-\sum_{i=1}^k|v_i|^2/C_k}
 \right)^{\varepsilon/2}\\
 &\quad\le
 \widetilde C_{\varepsilon,k}\lambda_t^{-(kd+3)}
 \left(\frac tN\right)^{1-\varepsilon}
 e^{-\sum_{i=1}^k|v_i|^2/\widetilde C_{\varepsilon,k}}.
\end{aligned}
\]
Indeed, the chosen $p$ satisfies $\frac{2p-kd}{2p+6}\left(1-\frac{\varepsilon}{2}\right)
 \ge \left(1-\frac{\varepsilon}{2}\right)^2
 \ge 1-\varepsilon,$ while $ \frac{p(kd+6)}{2p+6}\left(1-\frac{\varepsilon}{2}\right)
 +\frac{\varepsilon kd}{4}
 \le \frac{kd}{2}+3\left(1-\frac{\varepsilon}{2}\right)
 \le kd+3.$

For $t\ge N$, the Gaussian bound implies the same conclusion,
since $(t/N)^{1-\varepsilon}\ge1$.
At $t=0$, the error vanishes by the tensorized initial law. This proves the theorem.
\end{proof}

\subsection{Proof of Corollary~\ref{cor: w2 con}}

Fix $N\ge3$ and $t\ge0$, and put $\eta_t=\lambda_t^{-(2d+3)}(t/N)^{1-\varepsilon},$ $g(v)=e^{-c_\varepsilon|v|^2}.$

Theorem~\ref{th: gau tail}, applied with $k=2$, gives
\[
 |F_{N,2}(t,v,w)-f_t(v)f_t(w)|
 \le C_\varepsilon\eta_t g(v)g(w),
\]
where $c_\varepsilon>0$ is independent of $N,t$.
We also regard these densities as measures. Integrating in $w$ gives
\[
 |F_{N,1}(t,v)-f_t(v)|
 \le C_\varepsilon\eta_t g(v).
\]
Expanding the second moment and using exchangeability, we obtain,
for every Borel set $A\subset\R^d$,
\begin{align*}
     \E\!\left[\bigl(\mu^N_{\bV_t}(A)-f_t(A)\bigr)^2\right] =\frac{F_{N,1}(t,A)}{N}+\frac{N-1}{N}
       \bigl[F_{N,2}(t,A\times A)\bigr]-2f_t(A) F_{N,1}(t,A)+f_t(A)^2\\
 \le \frac{F_{N,1}(t,A)}{N}
   +C_\varepsilon\eta_t
        \bigl[g(A)^2+f_t(A)g(A)\bigr].
\end{align*}

Cauchy--Schwarz and $\sqrt{ab}\le(a+b)/2$ therefore yield
\[
 \E\Big[\left|\mu^N_{\bV_t}(A)-f_t(A)\right|\Big]
 \le \sqrt{\frac{F_{N,1}(t,A)}{N}}
   +C_\varepsilon\eta_t^{1/2}\bigl[f_t(A)+g(A)\bigr].
\]
Combining this with
$\E|\mu^N_{\bV_t}(A)-f_t(A)|\le F_{N,1}(t,A)+f_t(A)$ gives
\[
\begin{aligned}
 \E\Big[\left|\mu^N_{\bV_t}(A)-f_t(A)\right|\Big]
 &\le
 \min\left\{
  F_{N,1}(t,A)+f_t(A),
  \sqrt{\frac{F_{N,1}(t,A)+f_t(A)}{N}}
 \right\}\\
 &\quad+C_\varepsilon\eta_t^{1/2}
                      \bigl[f_t(A)+g(A)\bigr].
\end{aligned}
\]

Let $B_0=(-1,1]^d$ and $ B_n=(-2^n,2^n]^d\setminus(-2^{n-1},2^{n-1}]^d,
 \ n\ge1.$

Let $\mathcal Q_{n,\ell}$ be the partition of $B_n$ obtained by
intersecting it with the dyadic partition of $(-2^n,2^n]^d$
into $2^{d\ell}$ cubes, omitting empty intersections.
The deterministic transport estimate of Fournier and Guillin
\cite[Lemmas~5--6]{fournier2014particle} gives
\[
 \cW_2^2\!\left(\mu^N_{\bV_t},f_t\right)
 \le C_d\sum_{n,\ell\ge0}4^{n-\ell}
   \sum_{A\in\mathcal Q_{n,\ell}}
        \left|\mu^N_{\bV_t}(A)-f_t(A)\right|.
\]
Summing the preceding cell estimate and applying Cauchy--Schwarz,
\[
\begin{aligned}
 &\sum_{A\in\mathcal Q_{n,\ell}}
       \E\left|\mu^N_{\bV_t}(A)-f_t(A)\right|\\
 &\quad\le
 \min\left\{
  F_{N,1}(t,B_n)+f_t(B_n),
  2^{d\ell/2}
  \sqrt{\frac{F_{N,1}(t,B_n)+f_t(B_n)}{N}}
 \right\}\\
 &\qquad\quad+C_\varepsilon\eta_t^{1/2}
                         \bigl[f_t(B_n)+g(B_n)\bigr].
\end{aligned}
\]

For $0\le x\le2$, the scale sum satisfies
\begin{equation}\label{eq:w2-scale-sum}
 \sum_{\ell\ge0}4^{-\ell}
   \min\left\{x,2^{d\ell/2}\sqrt{x/N}\right\}
 \le C_d r_d(N)\sqrt{x}.
\end{equation}
Indeed, for $d\le3$, bound the minimum by its second argument
and sum $\sum_{\ell\ge0}2^{(d/2-2)\ell}$.
For $d\ge4$, choose $L=\lceil(\log_2N)/d\rceil$.
Using the second argument for $\ell\le L$ and the first for
$\ell>L$ bounds the left-hand side by
\[
 \sqrt{\frac{x}{N}}
    \sum_{\ell=0}^{L}2^{(d/2-2)\ell}
   +\frac{x}{3}4^{-L}.
\]
Since $4^{-L}\le N^{-2/d}$ and $x\le\sqrt2\sqrt{x}$,
this gives the logarithmic rate for $d=4$ and the rate
$N^{-2/d}$ for $d\ge5$.

Taking expectations in the transport inequality, applying Tonelli's
theorem and \eqref{eq:w2-scale-sum}, we obtain
\[
\begin{aligned}
 \E\!\left[\cW_2^2\!\left(\mu^N_{\bV_t},f_t\right)\right]
 &\le C_d r_d(N)\sum_{n\ge0}4^n
       \sqrt{F_{N,1}(t,B_n)+f_t(B_n)}\\
 &\quad+C_\varepsilon\eta_t^{1/2}
       \sum_{n\ge0}4^n\bigl[f_t(B_n)+g(B_n)\bigr].
\end{aligned}
\]
Assumption~(D) and
Corollary~\ref{prop:Bol_exponential_moments}
give uniform sixth moments for $f_t$ and $F_{N,1}(t)$.
Thus, for $n\ge1$,
\[
 F_{N,1}(t,B_n)+f_t(B_n)\le C2^{-6n},
\]
so the first sum is uniformly bounded.
The second sum is bounded by the second moments of $f_t$ and $g$,
using
\[
 \sum_{n\ge0}4^n\mathbf1_{B_n}(v)\le1+4|v|^2.
\]
This proves the desired estimate for $N\ge3$.

\section{Example I. Kac particle systems for Maxwell molecules}\label{sec: Kac}
\subsection{The Landau and Boltzmann equations}

We consider spatially homogeneous collisions in $\R^3$. In both models
$f_t$ denotes the velocity density, normalized by
\[
 \int_{\R^3}f_0(v)\,\ud v=1,\qquad
 \int_{\R^3}v f_0(v)\,\ud v=0,\qquad
 \int_{\R^3}|v|^2 f_0(v)\,\ud v=3.
\]
The conservative solutions considered below satisfy the same identities
at every time $t\ge0$.

\emph{Landau collisions.}
Let $I_3$ denote the identity matrix,
the pair operator on test functions and its diffusion matrix are
\[
 \cL\phi=(\nabla_v-\nabla_w)\cdot\bigl[a(v-w)(\nabla_v-\nabla_w)\phi\bigr],\qquad
 a(z)=|z|^2I_3-z\otimes z.
\]
The matrix $a$ is symmetric and nonnegative, and $a(z)z=0$.
Integration by parts shows that $\cL^*$ has the same divergence form.
Thus the Maxwell-molecule Landau equation is
\begin{equation}\label{eq:landau-equation}
 \partial_t f_t(v)
 =\int_{\R^3}(\nabla_v-\nabla_w)\cdot\bigl[a(v-w)(\nabla_v-\nabla_w)(f_t(v)f_t(w))\bigr]\,\ud w .
\end{equation}
Writing $b(z)=(\nabla\cdot a)(z)=-2z$ and $c=\nabla\cdot b=-6$, integration
by parts in $w$ and expansion of the divergence in $v$ give
\begin{equation}\label{eq: div-landau-equation}
 \begin{aligned}
  \partial_t f_t
  &=\nabla_v\cdot\bigl[(a*f_t)\nabla_v f_t-(b*f_t)f_t\bigr]\\
  &=(a*f_t):\nabla_v^2 f_t-(c*f_t)f_t .
 \end{aligned}
\end{equation}
For the covariance matrix $E(t)=\int v\otimes v\,f_t(v)\,\ud v$, the
normalizations above imply
\[
 (a*f_t)(v)=|v|^2I_3-v\otimes v+3I_3-E(t),\qquad
 (b*f_t)(v)=-2v,\qquad c*f_t=-6.
\]
Testing the first line of \eqref{eq: div-landau-equation} against
$v_\alpha v_\beta$ gives
\[
 E'(t)=2\int_{\R^3}(a*f_t)(v)f_t(v)\,\ud v-8E(t)
       =12\bigl(I_3-E(t)\bigr).
\]
In an eigenbasis of $E(0)$ we therefore have
\[
 E(t)=I_3+e^{-12t}\operatorname{diag}(D_1,D_2,D_3),
 \qquad \sum_{\alpha=1}^3D_\alpha=0,\qquad -1\le D_\alpha\le2,
\]
where $1+D_\alpha$ are the eigenvalues of $E(0)$.

\emph{Boltzmann collisions.}
Let
$B:[-1,1]\to[0,\infty]$ be measurable and assume
\[
 \bar b:=\int_{\mathbb S^2}(1-k\cdot\sigma)B(k\cdot\sigma)\,\ud\sigma
 <\infty ,
\]
where $\ud\sigma$ is surface measure. Rotation invariance makes this
integral independent of $k$.  The
Boltzmann equation for Maxwell molecules is
\begin{equation}\label{eq: Bol}
 \partial_t f_t(v)
 =\int_{\R^3}\int_{\mathbb S^2}
       \bigl[f_t(v')f_t(w')-f_t(v)f_t(w)\bigr]
       B(k\cdot\sigma)\,\ud\sigma\,\ud w,
\end{equation}
where $k=(v-w)/|v-w|$, $v'=\frac{1}{2}(v+w+|v-w|\sigma),\
 w'=\frac{1}{2}(v+w-|v-w|\sigma)$.

\subsection{The Kac particle systems}
In both cases the backward generator on $(\R^3)^N$ is
$\cL_N=N^{-1}\sum_{i<j}\cL^{ij}$, so every unordered pair carries weight
$1/N$. The law of the process solves the forward equation
$\partial_tF_N=\cL_N^*F_N$ of \eqref{eq:master}.

\emph{The Landau system.}
Let $(B^{i,j})_{i<j}$ be independent standard Brownian motions in
$\R^3$, independent of the initial velocities, and let
$B^{j,i}=-B^{i,j}$. Define
\[
 \sigma(z)=|z|\left(I_3-\frac{z\otimes z}{|z|^2}\right)\quad(z\ne0),
 \qquad \sigma(0)=0 .
\]
Then $\sigma(-z)=\sigma(z)$ and $\sigma(z)\sigma(z)^\top=a(z)$.
The conservative diffusion is
\begin{equation}\label{eq:particle-sde lau}
 \ud V_t^i=\frac2N\sum_{j\ne i}b(V_t^i-V_t^j)\,\ud t
 +\sqrt{\frac2N}\sum_{j\ne i}\sigma(V_t^i-V_t^j)\,\ud B_t^{i,j}.
\end{equation}
Indeed, each Brownian motion gives opposite increments to its two
particles. By It\^o's formula its pair contributes
$N^{-1}[a(v-w):(\nabla_v-\nabla_w)^2+2b(v-w)\cdot (\nabla_v-\nabla_w)]=N^{-1}\cL$ to the generator.

\emph{The Boltzmann system.}
For $\phi\in \mathcal{C}_b^2(\R^{3}\times \R^{3})$, the pair collision operator $\cL$ is defoned by 
\begin{align}\label{operatorB}
 \cL \phi(v,w) = \int_{\Sp^2} 
[\phi(v',w') 
-\phi(v,w)] B(\cos\theta)d\sigma,
\end{align} 
where $v'=\frac{v+w}{2}+\frac{|v-w|}{2}\sigma$, $w'=\frac{v+w}{2}-\frac{|v-w|}{2}\sigma$, $\cos\theta=\frac{v-w}{|v-w|}\cdot\sigma.$ 

For Boltzmann collisions, we assume the angular condition
\cite[(5)]{cortezfontbona2018}. More precisely, we assume that $B(\cos\theta)=0$ for
$\pi/2<\theta\le\pi$ and that, for some $\nu\in(0,1)$ and
$0<c_0\le c_1$,
\begin{equation}\label{eq:boltzmann-angular}
  c_0\theta^{-1-\nu}
  \le B(\cos\theta)\sin\theta
  \le c_1\theta^{-1-\nu},
  \qquad 0<\theta<\pi/2.
\end{equation}
In particular, the angular moment $\bar b$ defined below is finite.

For $i<j$, define
\[
 \begin{gathered}
 k_{ij}=\frac{v^i-v^j}{|v^i-v^j|},\qquad
 v_i'=\frac{v^i+v^j}{2}+\frac{|v^i-v^j|}{2}\sigma,\qquad
 v_j'=\frac{v^i+v^j}{2}-\frac{|v^i-v^j|}{2}\sigma,\\
 \Delta_{ij}(V,\sigma)=(v_i'-v^i)\be_i+(v_j'-v^j)\be_j.
 \end{gathered}
\]
Here multiplication by $\be_i$ places a vector in the $i$th velocity block of $\R^{3N}$. 

Let $(N_{ij})_{i<j}$ be independent Poisson random measures on
$\R_+\times\mathbb S^2\times\R_+$, independent of the initial
velocities, each with intensity $N^{-1}\ud s\,\ud\sigma\,\ud z$.
Write $\widetilde N_{ij}=N_{ij}-N^{-1}\ud s\,\ud\sigma\,\ud z$.
In compensated form the jump system is
\begin{equation}\label{eq:particle-sdeB}
 \begin{aligned}
 \bV_t={}&\bV_0+
 \sum_{i<j}\int_0^t\!\int_{\mathbb S^2}\!\int_0^\infty
     \Delta_{ij}(\bV_{s-},\sigma)\\[-2pt]
 &\hspace{3em}\times\mathbf1_{\{z\le B(k_{ij}(\bV_{s-})\cdot\sigma)\}}
       \,\widetilde N_{ij}(\ud s,\ud\sigma,\ud z)\\
 &+\frac{\bar b}{2N}\sum_{i<j}\int_0^t
      (V_s^i-V_s^j)(\mathbf e_j-\mathbf e_i)\,\ud s .
 \end{aligned}
\end{equation}
 The compensated integral is locally square integrable
because $\int_{\mathbb S^2}|\Delta_{ij}|^2 B(k_{ij}\cdot\sigma)
\,\ud\sigma=\bar b|v_i-v_j|^2$. The jump formula for test functions
therefore gives the generator $N^{-1}\sum_{i<j}\cL^{ij}$.

 \subsection{A Gaussian bound for the k-particle error}

\begin{cor}[k-particle error for Maxwell molecules]\label{cor:kac-maxwell-pair-error}
Let $F_N(t)$ be the law of the Landau system \eqref{eq:particle-sde lau}
or the Boltzmann system \eqref{eq:particle-sdeB}, started from
$f_0^{\otimes N}$. Let $f_t$ be a conservative classical solution of the
corresponding kinetic equation, \eqref{eq:landau-equation} or
\eqref{eq: Bol}, with initial density $f_0$. Assume that $f_0$ has
unit mass, mean zero, and energy three, that
$f_0\in W^{\infty,1}(\R^3)$, and that for some $L_0>0$,
\[
 f_0(v)\le L_0\exp\!\left(-|v|^2/L_0\right).
\]
For each $0<\varepsilon\le\tfrac13$, $2\le k\le N-1,$ there is a constant
$\widetilde C_{\varepsilon,k}>0$, independent of $N\ge 3$ and $t\ge0$,
such that, for almost every $v_1,\cdots,v_k\in\R^{3}$,
\[
    \bigl|F_{N,k}(t,v_1\cdots,v_k)-f^{\otimes k}_t(v_1\cdots,v_k)\bigr|
    \le \widetilde C_{\varepsilon,k} 
       \left(\frac tN\right)^{1-\varepsilon}
       \exp\!\left(-\frac{\sum_{i=1}^k|v_i|^2}{\widetilde C_{\varepsilon,k}}\right).
\]
The constant may depend on $\varepsilon$, $f_0,k$.
\end{cor}

\begin{proof}
We verify the hypotheses of Theorem~\ref{th: gau tail}. The conservation{\bf (A)  Momentum conservation and energy control.} and {\bf (C) Kinetic limit} are classical; for related results, see Feng and Wang for the
Landau equation~\cite{feng2026kac}. 

And for the
Boltzmann setting,   we use the conservative Boltzmann--Kac process constructed in
\cite[Lemma~8]{cortezfontbona2018}, after matching the collision-rate
normalization in \eqref{eq:master}. This process has c\`adl\`ag paths,
is unique in law, and preserves total momentum and energy. \cite[Theorem~1]{cortezfontbona2018}
gives the marginal convergence required in (C).
Moreover, \cite[Theorem~4]{cortezfontbona2018}
gives $\sup_{t\ge0}\int_{\R^3}|v|^6f_t(v)\,\ud v<\infty.$
The required initial moment is finite by the Gaussian bound.

It remains to verify {\bf (B) Fourier and Laplace duality} and {\bf (D) Fourier cancellation.} 

{\bf (B) Fourier and Laplace duality}
 For the Landau generator,
Recall that $b(z)=-2z$ and $a(z)=|z|^2\Id-z\otimes z$.
Recall that $b(z)=-2z$ and $a(z)=|z|^2\Id-z\otimes z$.
For any $x,y\in\R^3$,
\[
    b(x)\cdot y=b(y)\cdot x,
    \qquad
    a(x):(y\otimes y)
    =|x|^2|y|^2-(x\cdot y)^2
    =a(y):(x\otimes x).
\]

Consequently, for every $k,r$,
\begin{align*}
    b(v-w)\cdot (\nabla_{v}-\nabla_{w})\varphi
    &=\tau b(v-w)\cdot(\xi-\eta)\varphi\\
    &=b(\xi-\eta)\cdot (\nabla_{\xi}-\nabla_{\eta})\varphi,
\end{align*}
and
\begin{align*}
    a(v-w):(\nabla_{v}-\nabla_{w})^2\varphi
    &=\tau^2a(v-w):
      \bigl[(\xi-\eta)\otimes(\xi-\eta)\bigr]\varphi\\
    &=\tau^2a(\xi-\eta):
      \bigl[(v-w)\otimes(v-w)\bigr]\varphi\\
    &=a(\xi-\eta):(\nabla_{\xi}-\nabla_{\eta})^2\varphi.
\end{align*}
This proves \eqref{eq:self_duality_generator}.

For the Boltzmann generator, we fix a pair $(i,j)$ with nonzero relative vectors and put $k=(v-w)/|v-w|$ and $\ell=(\xi-\eta)/|\xi-\eta|$. Colliding the velocity pair gives
\begin{equation}\label{eq:velocity_exponent}
\xi\cdot v'+\eta\cdot w'
=\frac{(v+w)\cdot(\xi+\eta)}2
+\frac{|v-w|\,|\xi-\eta|}2\,\ell\cdot\sigma,
\end{equation}
whereas colliding the dual pair according to $\xi'=(\xi+\eta+|\xi-\eta|\omega)/2$ and $\eta'=(\xi+\eta-|\xi-\eta|\omega)/2$ gives
\begin{equation}\label{eq:dual_exponent}
v\cdot\xi'+w\cdot\eta'
=\frac{(v+w)\cdot(\xi+\eta)}2
+\frac{|v-w|\,|\xi-\eta|}2\,k\cdot\omega.
\end{equation}
Choose an orthogonal involution exchanging $k$ and $\ell$: a reflection with normal $k-\ell$ when $k\ne\ell$, and the identity otherwise. The corresponding change of variables $\omega\mapsto\sigma$ preserves surface measure and exchanges $\ell\cdot\omega$ with $k\cdot\sigma$, and $k\cdot\omega$ with $\ell\cdot\sigma$. Thus
\begin{align*}
&\int_{\mathbb S^2}B(\ell\cdot\omega)
 [\varphi(V,\Xi^{ij,\omega})-\varphi(V,\Xi)]\,\ud\omega\\
&\qquad=\int_{\mathbb S^2}B(k\cdot\sigma)
 [\varphi(V^{ij,\sigma},\Xi)-\varphi(V,\Xi)]\,\ud\sigma.
\end{align*}

If either relative vector vanishes, both contributions are zero.

{\bf (D) Fourier cancellation}

For the Landau case, a direct calculation gives
\begin{align}
 T(x,y)={}&a(x-y):[\nabla^2\hat f(x)\hat f(y)+\hat f(x)\nabla^2\hat f(y)-2\nabla\hat f(x)\otimes \nabla\hat f(y)]
 \notag\\
 &-4(x-y)\cdot[\nabla\hat f(x)\hat f(y)-\hat f(x)\nabla\hat f(y)],\label{eq:T-formula}\\
T(x,0)={}&a(x):\nabla^2\hat f(x)-(a(x):E)\hat f(x)-4x\cdot\nabla\hat f(x).
 \label{eq:T-axis}
\end{align}
Here centering gives $\nabla\hat f(0)=0$, while $\hat f(0)=1$ and $\nabla^2\hat f(0)=-E$.
The sixth moment bounds $\nabla^j\hat f$ uniformly for $0\le j\le6$.
In particular $|\hat f|\le1$, $|\nabla \hat f(x)|\le C\min\{|x|,1\}$,
and $\nabla^2\hat f$ is bounded. Formula \eqref{eq:T-formula} consequently gives
\begin{equation}\label{eq:pair-growth}
 |T(x,y)|+|R(x,y)|\le C(|x|^2+|y|^2),\qquad
 |\nabla^jR(x,y)|\le C(1+|x|^2+|y|^2),\quad0\le j\le4.
\end{equation}
Indeed differentiating through order four uses derivatives of
$\hat f$ through order six and polynomial coefficients of degree at
most two. The first bound also proves the bound for $T(x,0)$.

For Boltzmann collisions, Fourier duality gives
\[
  T_B(x,y)=\int_{\R^6}
  \cL_{v,w}\!\left[e^{-\mathrm i(x\cdot v+y\cdot w)}\right]
  f_t(v)f_t(w)\,\ud v\,\ud w.
\]
We differentiate the phase in $x$ and $y$, keeping the collision
map in the velocity variables. Each derivative of order $j\le4$
multiplies the phase by a monomial of degree $j$ in $(v,w)$, up
to a constant of modulus one. The first and second velocity
derivatives of the resulting test function along the collision
segment are bounded by
\[
  C_j(1+|x|^2+|y|^2)(1+|v|+|w|)^j,
\]
since the collision preserves $|v|^2+|w|^2$. The mean and second
moment of the collision increment against $B\,\ud\sigma$ are
$-\frac{\bar b}{2}(v-w,w-v)$ and $\bar b|v-w|^2$, respectively.
Taylor's formula for the compensated generator therefore bounds
its action on the differentiated test function by
\[
  C_j\bar b(1+|x|^2+|y|^2)(1+|v|+|w|)^{j+2}.
\]
The uniform sixth-moment bound justifies differentiation under
the integral and gives the required bounds through order four.

For the sharper bound on $T_B$ itself, the Taylor remainder is
bounded by $C\bar b(|x|^2+|y|^2)|v-w|^2$. In the first-order term,
we can replace the phase by $e^{-\mathrm i(x\cdot v+y\cdot w)}-1$
because
\[
  \int_{\R^6}(v-w)f_t(v)f_t(w)\,\ud v\,\ud w=0.
\]
Using $|e^{-\mathrm i(x\cdot v+y\cdot w)}-1|
\le |x||v|+|y||w|$ and the uniform second-moment bound gives
$|T_B(x,y)|\le C(|x|^2+|y|^2)$. These estimates, the definition
of $R$, and the moment bounds for the derivatives of
$\widehat f_t$ prove \eqref{eq:pair-growth} for Boltzmann collisions.

The function $R$ is symmetric and $R(x,0)=R(0,y)=0$.
Define $K=\nabla_x\nabla_yR(0,0)$ and $u(x)=\nabla_yR(x,0)-Kx$.
On $|x|\le1$, Taylor expansion of
$\nabla_yR(x,0)$ gives $|u(x)|\le C|x|^2$; on $|x|\ge1$ the
first-derivative bound in \eqref{eq:pair-growth} gives the same
estimate.

Applying Taylor's integral formula twice gives
\eqref{eq:defect-split} with
\[
 \rho(x,y)=\int_0^1\!\int_0^1(1-s)(1-t)
 \nabla_{xx}^2\nabla_{yy}^2R(sx,ty)[x,x,y,y]\ud s \ud t,
\]
which implies $|\rho(x,y)|\le C|x|^2|y|^2(1+|x|^2+|y|^2)$ since $\abs{ \nabla_{xx}^2\nabla_{yy}^2R(sx,ty)}\le C(1+|x|^2+|y|^2)$.

\end{proof}

\begin{rem}[Comparison with earlier results]\label{rem: com}
Corollary~\ref{cor:kac-maxwell-pair-error} gives Gaussian-weighted
pointwise marginal errors of almost order $N^{-1}$ on bounded
time intervals. At the empirical-measure level,
Corollary~\ref{cor: w2 con}, with $\lambda_t=1$ and $d=3$, gives
\[
 \E\!\left[\cW_2^2(\mu^N_{\bV_t},f_t)\right]
 \le C_\varepsilon\left[
   \left(\frac{t}{N}\right)^{(1-\varepsilon)/2}
   +N^{-1/2}\right].
\]

For  Maxwell collisions, with the $N$-uniform relaxation arguments of Fournier and
Guillin~\cite[Section~9]{fournier2017kac}
and Rousset~\cite{rousset2014n} to obtain
\[
 \sup_{t\ge0}
 \E\!\left[\cW_2^2(\mu^N_{\bV_t},f_t)\right]
 \le C_\varepsilon N^{-(1-\varepsilon)/2}.
\]

The improved rate requires stronger smoothness and Gaussian
tail assumptions on $f_0$.
\end{rem}

\section{Example II. Linear velocity alignment}
\label{sec:homogeneous-alignment}

For constant communication of strength $\kappa>0$, the particle and
kinetic equations are
\begin{align}
 \dot V^i&=\frac{\kappa}{N}\sum_{j=1}^N(V^j-V^i),
                      \qquad 1\le i\le N, \label{eq:cs-particles}\\
 \partial_t f_t(v)
   &=\kappa\,\nabla_v\cdot\left(f_t(v)
             \int_{\mathbb R^d}(v-w)f_t(w)\,dw\right).
                                          \label{eq:cs-kinetic}
\end{align}
We use unit mass. For mass $M$, normalizing the homogeneous equation
in \cite[Theorem~2.3]{cheng2026kinetic} gives $\kappa=\gamma M$.

\begin{cor}[Gaussian-weighted $k$-particle error]\label{thm:cs-pair}
Let $d\ge1$ and  the initial  be independent with a common centered
probability density $f_0\in\mathcal P_2(\R^d)\cap W^{\infty,1}(\R^d)$ 
satisfying $f_0(v)\le L_0 e^{- |v|^2/L_0}$ for some $L_0\ge 1$.
Let $f_t$ be the narrowly continuous
probability solution of \eqref{eq:cs-kinetic} with locally bounded
first moment and initial density $f_0$. For each $0<\varepsilon\le\tfrac13$, $2\le k\le N-1,$ there is a constant
$\widetilde C_{\varepsilon,k}>0$, independent of $N\ge 3$ and $t\ge0$,
such that, for almost every $v_1,\cdots,v_k\in\R^{d}$,
\[
    \bigl|F_{N,k}(t,v_1\cdots,v_k)-f^{\otimes k}_t(v_1\cdots,v_k)\bigr|
    \le \widetilde C_{\varepsilon,k} \lambda_t^{-(kd+3)}
       \left(\frac tN\right)^{1-\varepsilon}
       \exp\!\left(-\frac{\sum_{i=1}^k|v_i|^2}{\widetilde C_{\varepsilon,k}}\right).
\]
The constant may depend on $\varepsilon$, $d$, $f_0,k,\kappa$.
\end{cor}

\begin{proof}
Since the particle and kinetic equations are invariant under a common
rescaling of the velocities, we may assume
$\int_{\R^d}|v|^2f_0(v)\,\ud v=d$. The estimate in the original
variables follows by scaling back, with a change in the constants.

We denote $\overline V_0=N^{-1}\sum_{j=1}^N V_0^j$. The particle system
preserves the empirical mean, and its solution is
\[
 V_t^i=e^{-\kappa t}V_0^i+(1-e^{-\kappa t})\overline V_0.
\]
Consequently, $\sum_{i=1}^N|V_t^i|^2
 =N|\overline V_0|^2
   +e^{-2\kappa t}\sum_{i=1}^N|V_0^i-\overline V_0|^2,$ which verifies (A) with $\lambda_t=e^{-2\kappa t}$.

The kinetic equation preserves the mean, as follows by testing
against truncated coordinate functions and passing to the limit
using the locally bounded first moment. Since the initial mean
is zero, the equation reduces to
$\partial_t f_t=\kappa\nabla_v\cdot(vf_t)$. Its characteristic flow
gives
\[
 f_t(v)=e^{d\kappa t}f_0(e^{\kappa t}v).
\]
By the law of large numbers, $\overline V_0\to0$ in probability.
Thus, for each fixed $t\ge0$, the law of $V_t^1$ converges weakly
to the law of $e^{-\kappa t}V_0^1$, whose density is $f_t$.
This verifies (C).

For {\bf (B)}, the backward generator for one pair is
$\mathcal L_{v,w}=-\kappa(v-w)\cdot(\nabla_v-\nabla_w).$ Take the test function from {\bf (B)}, $\varphi_\tau(v,w;\xi,\eta)=e^{\tau(v\cdot\xi+w\cdot\eta)},
\qquad \tau\in\{-i,1\}.$ We get
\begin{align*}
    \mathcal L_{v,w}\varphi_\tau
=-\kappa\tau\,(v-w)\cdot(\xi-\eta)\,\varphi_\tau=
\mathcal L_{\xi,\eta}\varphi_\tau.
\end{align*}

For {\bf (D)}, since we work in centered variables, so that \(\hat f_t(0)=1\) and \(\nabla\hat f_t(0)=0\). Applying the  generator to \(\hat f_t(x)\hat f_t(y)\) gives
\[
T_t(x,y)
=-\kappa(x-y)\cdot
\bigl[\hat f_t(y)\nabla\hat f_t(x)-\hat f_t(x)\nabla\hat f_t(y)\bigr].
\]
In particular, \(T_t(x,0)=-\kappa x\cdot\nabla\hat f_t(x)\). Subtracting the two axis terms in (D) yields
\[
R_t(x,y)
=\kappa\bigl[
\hat f_t(y)\,y\cdot\nabla\hat f_t(x)
+\hat f_t(x)\,x\cdot\nabla\hat f_t(y)
\bigr].
\]
Let \(\Sigma_t=-D^2\hat f_t(0)=\int_{\mathbb R^d}v\otimes v\,f_t(v)\,dv\). The linear part of \(\nabla\hat f_t(x)\) at the origin is \(-\Sigma_t x\). Collecting the corresponding terms gives the decomposition required in (D),
\[
R_t(x,y)=x^{\mathsf T}K_t y+u_t(x)\cdot y+u_t(y)\cdot x+\rho_t(x,y),
\]
where
\[
\begin{aligned}
K_t=&-2\kappa\Sigma_t,\
u_t(x)
=\kappa\Big[
  \nabla\hat f_t(x)+\Sigma_t x
  +(1-\hat f_t(x))\Sigma_t x
\Big],\\
\rho_t(x,y)
&=\kappa\Big[
  (\hat f_t(y)-1)\,y\cdot\bigl(\nabla\hat f_t(x)+\Sigma_t x\bigr)
 +(\hat f_t(x)-1)\,x\cdot\bigl(\nabla\hat f_t(y)+\Sigma_t y\bigr)
\Big].
\end{aligned}
\]
For $1\le j\le6$, let $M_j=\int_{\R^d}|v|^j f_0(v)\,\ud v<\infty$.
The explicit formula for $f_t$ gives
\[
 \int_{\R^d}|v|^j f_t(v)\,\ud v=e^{-j\kappa t}M_j\le M_j.
\]
In particular, the sixth moment is bounded uniformly in time.  Taylor’s formula gives, for every \(t\ge0\) and \(x\in\mathbb R^d\),
\[
|1-\hat f_t(x)|\le M_1|x|,\qquad
|\nabla\hat f_t(x)|\le M_2|x|,\qquad
|\nabla\hat f_t(x)+\Sigma_t x|\le \tfrac12 M_3|x|^2.
\]
Together with \(\|\Sigma_t\|\le M_2\), these estimates imply
\[
\|K_t\|\le C,\qquad
|T_t(x,0)|\le C|x|^2,\qquad
|u_t(x)|\le C|x|^2,\qquad
|\rho_t(x,y)|\le C|x|^2|y|^2,
\]
with \(C\) independent of \(t\). This proves {\bf (D)}.

\end{proof}

\section{Example III. Interacting diffusions on the torus}
\label{sec:xie}

Fix $d\ge1$ and equip the unit torus $\mathbb T^d=\mathbb R^d/\mathbb Z^d$
with Haar probability measure. Let $K(x,y)$ depend on both particle
positions and consider the  system in \cite[(1.1)]{xie2025chaos}
\begin{equation}\label{eq:xie-system}
 \mathrm dX_i=\frac1N\sum_{\ell=1}^N K(X_i,X_\ell)\,\mathrm dt
         +\sqrt{2\sigma}\,\mathrm dW_i,\qquad 1\le i\le N .
\end{equation}
Here the $W_i$ are independent standard Brownian motions in $\mathbb R^d$,
and the sum includes self-interaction. Let the
initial positions be i.i.d.\ with density $\rho_0$, independently of the
noises. Its master equation is the \(N\)-particle Fokker–Planck equation

\begin{align}
\partial_t F_N(t,\mathbf x)
&=\sigma\sum_{i=1}^{N}\Delta_{x_i}F_N(t,\mathbf x)
-\frac1N\sum_{i,j=1}^{N}
\nabla_{x_i}\!\cdot\!\bigl(K(x_i,x_j)F_N(t,\mathbf x)\bigr),\\
F_N(0,\mathbf x)&=\prod_{i=1}^{N}\rho_0(x_i).
\end{align}

On the unit torus $\mathbb T=\mathbb R/\mathbb Z$, the interaction
kernel $K(x,y)=\kappa\sin(2\pi(y-x))$ gives the noisy Kuramoto model
for oscillators driven by independent Brownian motions
\cite{bertini2010dynamical,sakaguchi1988cooperative}.
When all oscillators have the same natural frequency, passing to a
frame rotating at that frequency removes the common drift
\cite[Sec.~1]{bertini2010dynamical}.

The limiting density $\rho_t$ solves
\begin{equation}\label{eq:xie-limit}
 \partial_t\rho=\sigma\Delta\rho-\nabla\cdot(\rho B[\rho]),\qquad
 B[\rho](x)=\int_{\mathbb T^d}K(x,y)\rho(y)\,dy,\qquad
 \rho(0)=\rho_0 .
\end{equation}
For $p,r\in\mathbb Z^d$, we define
\[
  \widehat K(p,r)
  :=\int_{\mathbb T^d\times\mathbb T^d}
    e^{-2\pi\mathrm i(p\cdot x+r\cdot y)}K(x,y)\ud x\ud y.
\]

\begin{theo}[Uniform-in-time pointwise marginal error]\label{thm:xie-pointwise}
Let $K\in C^\infty(\mathbb T^{2d};\mathbb R^d)$ and let $\rho_0$
be a smooth probability density. Assume that
$\sigma>600\sum_{p,r\in\mathbb Z^d}|\widehat K(p,r)|$.
Then for each fixed $k\ge1$ there exists
$C_k=C(k,d,K,\sigma,\rho_0)$ such that
\[
 \big\|F_{N,k}(t)-\rho_t^{\otimes k}\big\|_{L^\infty(\mathbb T^{dk})}
       \le \frac{C_k}{N}\min\{t,1\},
 \qquad N\ge k,\quad t\ge0 .
\]

\end{theo}

\begin{proof}
{\bf Step 1} For $n\in(\mathbb Z^d)^j$ let
$\widehat h(n)=\int e^{-2\pi\mathrm{i}n\cdot x}h(x)\,dx$,
$\langle n\rangle=(1+|n|^2)^{1/2}$, and
$\|h\|_{j,s}=\sup_n\langle n\rangle^s|\widehat h(n)|$.
The diffusion condition in the theorem is sufficient for Xie's
Fourier estimate by~\cite[(4.10) and (5.7)]{xie2025chaos}.
In particular, \cite[(5.4)]{xie2025chaos} gives, for each fixed
$j\ge1$, 
\begin{equation}\label{eq:xie-seed}
 \sup_{N\ge j,\,t\ge0}N\|F_{N,j}-\rho_t^{\otimes j}\|_{j,0}\le C_j .
\end{equation}

For functions of $j$ or $j+1$ variables, respectively, we write
\[
 A_j [h]=-\sum_{i,\ell=1}^j\nabla_i\cdot(K(x_i,x_\ell)h),\qquad
 B_j [h]=-\sum_{i=1}^j\nabla_i\cdot
             \int_{\mathbb T^d}K(x_i,y)h(x_1,\ldots,x_j,y)\,dy .
\]
 Integrating the forward
equation over the untagged particles gives for $j=1,\cdots, N$
\begin{align}
     (\partial_t-\sigma\sum_{i=1}^j\Delta_{x_i})F_{N,j}
   =&N^{-1}A_j[F_{N,j}]
   +\Big(1-\frac{j}{N}\Big)B_j[F_{N,j+1}],\nonumber\\
    (\partial_t-\sigma\sum_{i=1}^j\Delta_{x_i})\rho_t^{\otimes j}
   &=B_j[\rho_t^{\otimes (j+1)}],\label{eq: rhoj}
\end{align}
When $j=N$ only the term containing $F_{N,j+1}$ is omitted.
Hence
\begin{align}
 (\partial_t-\sigma\sum_{i=1}^j\Delta_{x_i})(F_{N,j}-\rho_t^{\otimes j})
   &=H_j:=N^{-1}A_j[F_{N,j}-\rho_t^{\otimes j}]\nonumber\\
   +\Big(1-\frac{j}{N}\Big)B_j[F_{N,j+1}-\rho_t^{\otimes (j+1)}]
          +&N^{-1}A_j[\rho_t^{\otimes j}]-\frac{j}{N} B_j[\rho_t^{\otimes (j+1)}].                         \label{eq:xie-hierarchy}
\end{align}

For each integer $s\ge0$, smoothness of $K$ gives
$k_s=\sum_{p,r\in\mathbb Z^d}\langle(p,r)\rangle^s|\widehat K(p,r)|<\infty$.
Expanding $K$ in its Fourier series gives
\begin{align}
 |\widehat{A_j [h]}(n)|
   &\le C_{j,s}k_s |n|\langle n\rangle^{-s}\|h\|_{j,s},\label{fourier: Aj}\\
 |\widehat{B_j [h]}(n)|
   &\le C_{j,s}k_s |n|\langle n\rangle^{-s}\|h\|_{j+1,s}\label{fourier: Bj}.
\end{align}

{\bf Step 2}
We prove by induction on the integer $s\ge0$ that, for every fixed $j\ge1$,
\[
 \sup_{t\ge0}\|\rho_t^{\otimes j}\|_{j,s}
 +\sup_{N\ge j,\,t\ge0}
     N\|F_{N,j}(t)-\rho_t^{\otimes j}\|_{j,s}
 \le C_{j,s}.
\]

For $s=0$, the first term equals one because $\rho_t^{\otimes j}$
is a probability density, and the second is bounded by
\eqref{eq:xie-seed}.

Suppose the estimate holds at weight $s$ for every fixed $j$, and
fix a level $j$. Recall \eqref{eq: rhoj} and \eqref{eq:xie-hierarchy}, for the terms containing $A_j$, the induction hypothesis at level $j$
bounds $\|\rho_t^{\otimes j}\|_{j,s}$ and
$N\|F_{N,j}-\rho_t^{\otimes j}\|_{j,s}$. For the terms containing
$B_j$, we use the hypothesis at level $j+1$. In particular, for $N>j$,
\[
 (N-j)\|F_{N,j+1}-\rho_t^{\otimes(j+1)}\|_{j+1,s}
 \le \frac{N-j}{N}\,C_{j+1,s}\le C_{j+1,s}.
\]
When $N=j$, the term containing $F_{N,j+1}$ is absent, while
the product term $-jB_j[\rho_t^{\otimes(j+1)}]$ remains in $NH_j$. The Fourier estimates for $A_j$ and $B_j$ therefore give
\[
 \bigl|\widehat B_j[\rho_t^{\otimes(j+1)}](n)\bigr|
 +N\bigl|\widehat{H_j}(t,n)\bigr|
 \le C_{j,s}|n|\langle n\rangle^{-s},
\]
uniformly in $t\ge0$ and $N\ge j$.

Indeed, for non zero $n=(n_1,\ldots,n_j)\in(\mathbb Z^d)^j$, we rewrite \eqref{eq: rhoj} and \eqref{eq:xie-hierarchy} by 

\begin{align}
 \left(\partial_t+4\pi^2\sigma|n|^2\right)
 \widehat\rho_t^{\otimes j}(n)
 &=\widehat B_j(\rho_t^{\otimes(j+1)})(n),
 \label{eq:rhoj-fourier}\\
 \left(\partial_t+4\pi^2\sigma|n|^2\right)(\hat F_{N,j}-\hat \rho_t^{\otimes j})(n)&=N^{-1}\hat A_j[F_{N,j}-\rho_t^{\otimes j}]\nonumber\\
   +\Big(1-\frac{j}{N}\Big)\hat B_j[F_{N,j+1}-\rho_t^{\otimes (j+1)}]
          +&N^{-1}\hat A_j[\rho_t^{\otimes j}]-\frac{j}{N} \hat B_j[\rho_t^{\otimes (j+1)}].
\end{align} 
These imply
\begin{align}
     \widehat\rho_t^{\otimes j}(n)
=&e^{-4\pi^2\sigma|n|^2t}\widehat\rho_0^{\otimes j}(n)
 +\int_0^t e^{-4\pi^2\sigma|n|^2(t-r)}
       \widehat B_j(\rho_r^{\otimes(j+1)})(n)\,dr,\nonumber\\
    N\bigl(\widehat F_{N,j}(t)-\widehat\rho_t^{\otimes j}\bigr)(n)
 &=\int_0^t e^{-4\pi^2\sigma|n|^2(t-r)}
 \Bigl[
    \widehat A_j(F_{N,j}(r)-\rho_r^{\otimes j})(n)\nonumber\\
 &\qquad +(N-j)
    \widehat B_j(F_{N,j+1}(r)-\rho_r^{\otimes(j+1)})(n)\nonumber\\
 &\qquad +\widehat A_j(\rho_r^{\otimes j})(n)
          -j\widehat B_j(\rho_r^{\otimes(j+1)})(n)
 \Bigr]\,dr \label{eq: fourier: F-rho}.    
\end{align}

By \eqref{fourier: Aj} and \eqref{fourier: Bj}, the Fourier estimates for $A_j$ and $B_j$ thus bound each forcing
term by $C|n|\langle n\rangle^{-s}$, uniformly in $r$ and $N$.
For $n\ne 0$, taking absolute values in the identity \eqref{eq: fourier: F-rho} and integrating gives

\begin{align}\label{ineq: fourier: NF-rho}
 N\bigl|(\widehat F_{N,j}(t)-\widehat\rho_t^{\otimes j})(n)\bigr|
 &\le C_{j,s}|n|\langle n\rangle^{-s}
       \frac{1-e^{-4\pi^2\sigma|n|^2t}}{4\pi^2\sigma|n|^2}.
\end{align}

For $n\ne0$, since $|n|\ge1$, \eqref{ineq: fourier: NF-rho}
implies
\[
 N\bigl|(\widehat F_{N,j}(t)
            -\widehat{\rho_t^{\otimes j}})(n)\bigr|
 \le C_{j,s}\langle n\rangle^{-s-1}.
\]
Applying the same heat multiplier estimate to the first
Duhamel identity gives
\[
 \bigl|\widehat\rho_t^{\otimes j}(n)\bigr|
 \le e^{-4\pi^2\sigma|n|^2t}
        \bigl|\widehat\rho_0^{\otimes j}(n)\bigr|
      +C_{j,s}\langle n\rangle^{-s-1}.
\]
Since $\rho_0$ is smooth, its tensor product satisfies
\[
 \bigl|\widehat\rho_0^{\otimes j}(n)\bigr|
 \le C_{j,s+1}\langle n\rangle^{-s-1}.
\]
Consequently, both terms in the induction statement are bounded
at weight $s+1$ for nonzero frequencies. At $n=0$, mass conservation
gives $\widehat F_{N,j}(t,0)
 =\widehat\rho_t^{\otimes j}(0)=1,$
so the error vanishes. This completes the induction step for
every fixed $j$.

Finally, take $j=k$ and $s=dk+2$ in
\eqref{ineq: fourier: NF-rho}. For $n\ne0$,
\[
 \frac{1-e^{-4\pi^2\sigma |n|^2t}}{4\pi^2\sigma |n|^2}
 \le \min\!\left\{t,\frac{1}{4\pi^2\sigma |n|^2}\right\}
 \le \max\!\left\{1,\frac{1}{4\pi^2\sigma}\right\}\min\{t,1\}.
\]
Using $|n|\langle n\rangle^{-dk-2}\le\langle n\rangle^{-dk-1}$
and the vanishing of the error at $n=0$, we obtain, for every
$n\in\mathbb Z^{dk}$,
\begin{align*}
    | (\widehat F_{N,k}(t)-\widehat\rho_t^{\otimes k})(n)|
\le \frac{C_k}{N}\min\{t,1\}\langle n\rangle^{-dk-1}.
\end{align*}

{\bf Step 3}
Since $\sum_{n\in\mathbb Z^{dk}}\langle n\rangle^{-(dk+1)}<\infty$,
the Fourier series of $F_{N,k}(t)-\rho_t^{\otimes k}$ converges
absolutely and uniformly. By Fourier inversion (or see \cite[Chapter~3, \S~5, Problem~1(b), p.~153]{stein2011functional}), for every
$x\in\mathbb T^{dk}$,
\begin{align*}
 \bigl|F_{N,k}(t,x)-\rho_t^{\otimes k}(x)\bigr|
 &=
 \left|\sum_{n\in\mathbb Z^{dk}} e^{2\pi\mathrm{i}n\cdot x}
 \bigl(\widehat F_{N,k}(t)-\widehat\rho_t^{\otimes k}\bigr)(n)\right|\\
 &\le \sum_{n\in\mathbb Z^{dk}}
 \left|\bigl(\widehat F_{N,k}(t)-\widehat\rho_t^{\otimes k}\bigr)(n)\right|\\
 &\le \frac{C_k}{N}\min\{t,1\}
       \sum_{n\in\mathbb Z^{dk}}\langle n\rangle^{-(dk+1)}.
\end{align*}
Taking the supremum over $x$ and absorbing the finite sum into $C_k$
gives
\[
 \bigl\|F_{N,k}(t)-\rho_t^{\otimes k}\bigr\|_{L^\infty(\mathbb T^{dk})}
 \le \frac{C_k}{N}\min\{t,1\}.
\]
\end{proof}
\subsection*{Acknowledgments}  
The author would like to thank Xuanrui Feng and Zhenfu Wang
for many helpful discussions.

\bibliography{refn}
\bibliographystyle{abbrv}

\end{document}